\documentclass[11pt]{article}
\usepackage[T1]{fontenc}
\usepackage[utf8]{inputenc}
\usepackage{lmodern}
\usepackage[left=22mm,right=22mm,top=21mm,bottom=24mm]{geometry}
\usepackage{amsmath,amssymb,amsthm,mathtools}
\usepackage{enumitem,booktabs,microtype}
\usepackage{graphicx}
\usepackage{algorithm,algpseudocode}
\usepackage[hidelinks,hypertexnames=false]{hyperref}
\usepackage[nameinlink,capitalize]{cleveref}
\usepackage[compact]{titlesec}
\AtBeginDocument{%
  \setlength{\abovedisplayskip}{7pt plus 2pt minus 3pt}%
  \setlength{\belowdisplayskip}{7pt plus 2pt minus 3pt}%
  \setlength{\abovedisplayshortskip}{4pt plus 2pt minus 2pt}%
  \setlength{\belowdisplayshortskip}{4pt plus 2pt minus 2pt}}
\titlespacing*{\section}{0pt}{1.55ex plus .35ex}{.75ex}
\titlespacing*{\subsection}{0pt}{1.25ex plus .3ex}{.55ex}
\titleformat{\section}{\normalfont\large\bfseries}{\thesection.}{.5em}{}
\titleformat{\subsection}{\normalfont\normalsize\bfseries}{\thesubsection.}{.5em}{}
\setlist{topsep=2pt,itemsep=1pt,parsep=0pt,leftmargin=*}
\makeatletter
\renewcommand{\maketitle}{%
  \begin{center}
    {\Large\bfseries \@title\par}\vskip .45em
    {\normalsize\lineskip .5em\begin{tabular}[t]{c}\@author\end{tabular}\par}
    \vskip .35em {\small\@date\par}
  \end{center}\par\vskip .35em\@thanks\vskip .7em}
\makeatother
\renewenvironment{abstract}
  {\small\begin{center}\bfseries Abstract\end{center}\vspace{-.6em}\small}
  {\par\vspace{.6em}}
\newtheorem{theorem}{Theorem}[section]
\newtheorem{proposition}[theorem]{Proposition}
\newtheorem{lemma}[theorem]{Lemma}
\theoremstyle{remark}

\newcommand{\R}{\mathbb R}
\newcommand{\E}{\mathbb E}
\newcommand{\eps}{\varepsilon_N}
\newcommand{\norm}[1]{\lVert #1\rVert}
\newcommand{\HS}{\mathrm{HS}}
\newcommand{\diag}{\operatorname{diag}}
\newcommand{\spec}{\operatorname{spec}}
\newcommand{\Oracle}{\mathcal O}
\newcommand{\proofin}[1]{\par\noindent\textit{Proof.} See \cref{#1}.}

\title{Chebyshev-Exact Acceleration under Gradient Variation}
\author{Dmitry Pasechnyuk-Vilensky\thanks{Mohamed bin Zayed University of Artificial Intelligence, Abu Dhabi, UAE. \texttt{dmivilensky1@gmail.com}},
Martin Tak\'{a}\v{c}\thanks{Mohamed bin Zayed University of Artificial Intelligence, Abu Dhabi, UAE. \texttt{Takac.MT@gmail.com}}}
\date{}

\begin{document}
\maketitle
\begin{abstract}
The Chebyshev polynomial optimally contracts the initial error of a
quadratic problem, but does not determine how errors in successive
gradient evaluations reach the final iterate. We characterize this
freedom by a factorization of the polynomial's Bezoutian and construct
two realizations with constant vector memory. Among fixed-coefficient
scalar linear histories with the prescribed Chebyshev terminal, the first attains the
exact finite-horizon optimum for additive errors with a shared energy
budget and for mean-square error under additive martingale noise.
The second attains the exact finite-horizon optimum for the local response to
linearly relative errors and for first-order Hessian variation
at every horizon, including an explicit parity correction at odd horizons.
The Hessian-variation result holds for both operator and
Hilbert--Schmidt energy budgets. The lower bounds allow arbitrary real coefficients and
arbitrary memory. Both methods use exactly $N$ gradient evaluations
and retain the exact Chebyshev terminal polynomial.
Experiments on quantized distributed regression and consensus with a
varying communication channel confirm the finite response predictions.
\end{abstract}

\section{Introduction}

An optimal polynomial need not have an optimal realization. On a
quadratic objective, a fixed-coefficient scalar linear history with $N$ gradient calls
produces a polynomial in the Hessian applied to the initial error. If only a spectral
interval is known, the smallest worst-case contraction is given by
the normalized Chebyshev polynomial. Many histories produce this
same terminal polynomial, while propagating errors in their gradient
evaluations differently. We study this freedom under \emph{gradient
variation}: oracle evaluations may deviate from a fixed quadratic
gradient through additive errors or through changes of the Hessian
between calls.

The dependence on realization is classical. Ordering the reciprocal
Chebyshev roots gives gradient steps with the same terminal in every
order, but very different intermediate amplification. Lebedev and
Finogenov constructed stable orderings~\cite{LF1973}; these schedules
returned to optimization in~\cite{AGZ2021}. The Chebyshev
semi-iteration of Golub and Varga~\cite{GV1961,GV1961II} supplies a short
recurrence, whose rounding behaviour is studied in~\cite{GR2002}.
We ask: \emph{among all fixed-coefficient linear histories with the
Chebyshev terminal, what is the least possible sensitivity to gradient
errors, and can it be attained with constant vector memory?}

\paragraph{Main results.}
A two-variable Bezoutian identity links each query to the transfer
of its oracle error into the terminal iterate. Endpoint evaluations give
sharp lower bounds, including a four-corner bound at odd horizons.
Two factorizations attain them.
\begin{enumerate}[label=(\arabic*)]
\item For additive errors, Flat Chebyshev uses four physical vector
slots and attains the exact terminal-distance optimum under a shared
energy budget. For additive martingale noise of conditional variance
at most $\sigma^2$ per call, its exact worst-case MSE is
$\eps^2r^2+\sigma^2(1-\eps)^2/(\mu^2N)$
(\cref{thm:additive}).
\item For errors proportional to query distance, Balanced Chebyshev
uses six slots and attains the universal local energy lower bound at
every horizon, with Hessian-variation gain
$A_N=2\eps N^{3/2}\sigma_N/(L-\mu)$, where
$\sigma_N=1$ for even $N$ and
$\sigma_N^2=1+(N-1)/((N+1)N^2)$ for odd $N$
(\cref{thm:linear}).
\end{enumerate}
Here $\eps$ is the Chebyshev contraction and $r$ bounds the initial
distance. The comparison class allows arbitrary signs and arbitrary vector
memory. All coefficients are computed from $N$ and $[\mu,L]$;
each method makes exactly $N$ gradient calls. Complete proofs are in
the appendices.

\paragraph{Polynomial realizations and internal stability.}
Inexact Krylov analysis already tracks the accumulation of
matrix--vector errors~\cite{ES2004}; its Chebyshev analysis uses
second-kind polynomials to control terminal errors. Internal
stability of Runge--Kutta methods likewise separates the terminal
stability polynomial from the propagation of stage residuals
\cite{KLP2014}. Changing a Shu--Osher representation can alter those
residual responses, while the transfer of errors in the physical
right-hand-side evaluations is invariant under that rewriting
\cite[Remark~2.4]{KLP2014}. Our freedom is to change the underlying
query history. The double-adjoint Chebyshev recurrences of
Almuslimani and Vilmart~\cite{AV2021} are a particularly close
predecessor: they preserve the stability polynomial and reverse the
stage construction. We use related polynomial ingredients to balance
the physical responses, or the response--query products, exactly.
Stochastic stabilized methods such as SRKCD~\cite{SW2023} reuse one
minibatch across the internal stages of each Runge--Kutta step,
giving a different temporal noise model.

\paragraph{Averaging and stochastic acceleration.}
The asymptotically efficient covariance of averaged stochastic
approximation is classical~\cite{PJ1992}. Flammarion and
Bach~\cite{FB2015} relate averaging and acceleration through a common
second-order recursion; Dieuleveut, Flammarion and Bach~\cite{DFB2017}
and Jain et al.~\cite{Jain2018} give accelerated least-squares
guarantees, while multistage methods achieve optimal stochastic orders
on general smooth strongly convex objectives~\cite{AFGO2019}.
Thus neither a $1/N$ variance term nor its combination with
acceleration is new. Here the objective is the exact finite constant
subject to a prescribed Chebyshev terminal and $N$ fresh noisy calls.
\Cref{app:comparisons} makes this distinction explicit using the
finite response formulas of the selected averaging and multistage methods.

\paragraph{Robustness and memory.}
Control-theoretic analyses quantify convergence and robustness of
first-order methods through IQCs~\cite{LRP2016}, stationary
mean-square sensitivity~\cite{MRJ2021,VSL2025}, and whole-trajectory
$\ell_2$ gains~\cite{Gurbuz2025}. Function-model inexact oracles
are analyzed in~\cite{DGN2014}, and relative-gradient errors by
frequency-domain criteria in~\cite{Gannot2022}. Our gains map a shared
temporal energy budget to one finite terminal response.
Memory itself is also a classical resource: stationary linear
iterations~\cite{Arjevani2016}, deeper extrapolation histories
\cite{DD2018}, bundle-like gradient memory~\cite{NF2022}, low-storage
Runge--Kutta schemes~\cite{Ketcheson2010}, and time-varying
realization theory~\cite{Dewilde1998} provide different frameworks.
The contribution here is an explicit constant-memory realization of
the sharp finite-horizon bounds within the declared oracle model.

For Hessian variation, the sine--Jacobi method~\cite[Theorem~5.2]{PartI} improves
on the classical three-term recurrence with the same terminal;
\cite[Theorem~1.2]{PartII} gives a nearly matching lower bound within a positive
two-term class. Our Balanced construction attains the unrestricted
bound at every horizon by using a longer, still constant, history. The quantitative
comparison is given in \cref{sec:linear}.
\Cref{sec:experiments} tests both constructions on problems whose spectra
and noise laws permit instance-specific predictions before simulation.

\paragraph{Formal verification.}
The theoretical results and algorithms have formal proofs in Lean. The package is available at
\href{https://github.com/dmivilensky/PolynomialRealizationsProgram/tree/main/bezout}{\texttt{PolynomialRealizationsProgram/}\allowbreak\texttt{bezout}}\footnote{\url{https://github.com/dmivilensky/PolynomialRealizationsProgram/tree/main/bezout}}.

\paragraph{Source code.}
The code for the numerical experiments and figure generation is available at
\href{https://github.com/dmivilensky/PolynomialRealizationsProgram/tree/main/bezout-code}{\texttt{PolynomialRealizationsProgram/}\allowbreak\texttt{bezout-code}}\footnote{\url{https://github.com/dmivilensky/PolynomialRealizationsProgram/tree/main/bezout-code}}.

\section{Histories and their Bezoutian}
\label{sec:setting}

Fix $N\ge2$, $0<\mu<L$, and write
\begin{equation}\label{eq:notation}
 \Delta=L-\mu,\qquad \eta=\frac{L+\mu}{\Delta},\qquad
 C_s=T_s(\eta),\qquad \eps=C_N^{-1},\qquad n=N-1.
\end{equation}
The Chebyshev polynomials $T_s(\cos t)=\cos(st)$ and
$U_s(\cos t)=\sin((s+1)t)/\sin t$ satisfy the same three-term
recurrence. In particular, $T_s(1)=1$, $U_s(1)=s+1$,
$T_N'=NU_{N-1}$, and $|T_s(z)|\le1$ on $[-1,1]$.
The prescribed terminal is
\begin{equation}\label{eq:terminal}
 p_N(\lambda)=\eps T_N\bigl(\eta-2\lambda/\Delta\bigr),
 \qquad \max_{\mu\le\lambda\le L}|p_N(\lambda)|=\eps.
\end{equation}
It is the minimax polynomial of degree at most $N$ with $p_N(0)=1$;
see, e.g.,~\cite{Rivlin}.

Consider $f(x)=\tfrac12(x-x_*)^TH(x-x_*)$, where
$\mu I\preceq H\preceq LI$. A history has the form
\begin{equation}\label{eq:history}
 y_s=x_0-\sum_{j<s}a_{sj}g_j,\qquad
 g_s=H(y_s-x_*)+w_s,\qquad
 x_N=x_0-\sum_{s<N}b_sg_s.
\end{equation}
All scalar coefficients are fixed before the first call. They may
depend on $(N,\mu,L)$ and have arbitrary signs. Let $\mathfrak C_N$
contain all such histories whose noiseless output is
$x_*+p_N(H)(x_0-x_*)$. Memory is unrestricted in this comparison
class; only the proposed implementations have bounded storage.
No additional exact Hessian products are available.
Vector-slot counts include all working query and oracle-answer buffers
and permit reuse of the input buffer once initialized. If an immutable
copy of $x_0$ is retained, add one slot to each count. Scalar coefficients
and the oracle's own workspace are counted separately.
The analysis is in exact arithmetic, with access to the oracle
$\Oracle(y)=H(y-x_*)+w$.
Vector norms are Euclidean; matrix norms are operator norms unless
marked $\HS$. The polynomial $\pi_s$ describes the noiseless query.
The \emph{physical response} $\Phi_s$ transfers an error in the actual
oracle call $s$ to the terminal output; it does not describe a residual
inserted into an internal recurrence.
For a scalar polynomial $a$, $\norm{a}_I=\max_{\lambda\in I}|a(\lambda)|$.
The divided difference below is the Bezoutian of $(T_N,1)$, up to
the factor $1/2$; Bezoutians and their realization-theoretic role
are classical~\cite{HF1989}. The degree order in its factorization
will encode causality of the gradient calls.

\begin{theorem}[Realization identity]\label{thm:bezout}
Every history in $\mathfrak C_N$ has nominal query polynomials
$\pi_s$ and physical response polynomials $\Phi_s$ such that
\begin{align}
 y_s\big|_{w=0}-x_*&=\pi_s(H)(x_0-x_*),\nonumber\\
 x_N-x_*&=p_N(H)(x_0-x_*)+\sum_{s<N}\Phi_s(H)w_s,\label{eq:response}\\
 \sum_{s<N}\Phi_s(\lambda)\pi_s(\nu)
 &=\frac{p_N(\lambda)-p_N(\nu)}{\lambda-\nu}.
 \label{eq:physical-bezout}
\end{align}
The degrees are $\deg\pi_s=s$ and $\deg\Phi_s=N-1-s$.
The last identity extends to $\lambda=\nu$ by continuity.
Set $z(\lambda)=\eta-2\lambda/\Delta$, and define
$q_s(z(\lambda))=\pi_s(\lambda)$,
$\Phi_s(\lambda)=-4\eps f_s(z(\lambda))/\Delta$. Then
\begin{equation}\label{eq:bezout}
 B_N(x,y):=\frac{T_N(x)-T_N(y)}{2(x-y)}
   =\sum_{s=0}^{n}f_s(x)q_s(y),\qquad q_s(\eta)=1.
\end{equation}
Conversely, any graded normalized basis $\deg q_s=s$,
$q_s(\eta)=1$, determines a unique history in $\mathfrak C_N$
and its unique factorization \eqref{eq:bezout}.
\end{theorem}
\proofin{app:bezout}

Two evaluations of the same identity give the basic lower bounds:
\begin{equation}\label{eq:corners}
 \sum_s\Phi_s(\mu)=-S_N,\qquad
 \sum_s\Phi_s(\mu)\pi_s(\mu)=-D_N,\qquad
 S_N=\frac{1-\eps}{\mu},\quad D_N=\frac{2\eps N^2}{\Delta}.
\end{equation}
The additive problem reads the Bezoutian at $(1,\eta)$; the basic linear
bound reads it at $(1,1)$. Cauchy--Schwarz makes equal responses
optimal for the first constraint, and equal response--query products
optimal for the second. At odd horizons all four corners
$(\pm1,\pm1)$ strengthen the linear bound and force a parity correction
even for histories with arbitrary signs and memory. The two constructions
attain the respective bounds while controlling the whole spectral
interval with constant vector memory; the second balances products
separately within each parity class at odd horizons.

\section{Additive errors: robust and stochastic optima}
\label{sec:additive}

Let $r,t,\sigma\ge0$ and $\norm{x_0-x_*}\le r$.
For a history $\mathcal R$, define its
worst-case terminal distance under a shared additive energy budget by
\[
 R_{\rm add}(\mathcal R;r,t)
 :=\sup\left\{\norm{x_N-x_*}:\sum_{s<N}\norm{w_s}^2\le t^2\right\}.
\]
All suprema also range over dimensions, admissible Hessians and initial
points. In the stochastic model $H,x_0$ are deterministic,
$(\mathcal F_s)$ is an increasing filtration, the query $y_s$ is
$\mathcal F_s$-measurable, the error $w_s$ is
$\mathcal F_{s+1}$-measurable, and
\begin{equation}\label{eq:martingale}
 \E[w_s\mid\mathcal F_s]=0,\qquad
 \E[\norm{w_s}^2\mid\mathcal F_s]\le\sigma^2.
\end{equation}
Let $R_{\rm mse}(\mathcal R;r,\sigma)$ be the corresponding worst-case
$\E\norm{x_N-x_*}^2$. Independence is not required, but conditional
centering excludes general temporally correlated errors.

\begin{theorem}[Exact additive optima]\label{thm:additive}
For every $N,\mu,L,r,t,\sigma$ as above,
\begin{align}
 \inf_{\mathcal R\in\mathfrak C_N}R_{\rm add}(\mathcal R;r,t)
 &=\eps r+\frac{tS_N}{\sqrt N},\label{eq:add-opt}\\
 \inf_{\mathcal R\in\mathfrak C_N}R_{\rm mse}(\mathcal R;r,\sigma)
 &=\eps^2r^2+\frac{\sigma^2S_N^2}{N}.
 \label{eq:mse-opt}
\end{align}
Both infima are attained by the same four-slot Flat realization
in \cref{alg:hall}.
\end{theorem}

Here is its scalar preparation. Put $u_s=U_s(\eta)$,
$u_{-1}=0$, and
\begin{equation}\label{eq:hall-data}
\begin{aligned}
 a_0&=\tfrac12u_n,\quad a_m=u_{n-m}\ (m>0),\quad
 A_m=\sum_{j=0}^ma_j,\quad M=A_n,\\
 d&=M/N,\qquad R_m=A_m-md,\qquad \tau_s=R_{n-s}/d-1.
\end{aligned}
\end{equation}
All $\tau_s$ are nonnegative and $\tau_0=0$.

The construction follows directly from \eqref{eq:bezout}. Set
\begin{equation}\label{eq:hall-factors}
 H_0=1,\quad H_m=(1-a_m/R_m)H_{m-1}+(a_m/R_m)T_m,\qquad
 f_{n-m}=dH_m,\qquad
 q_s=(1+\tau_s)\frac{U_s}{u_s}
       -\tau_s\frac{U_{s-1}}{u_{s-1}},
\end{equation}
where the second term is absent at $s=0$. Each $H_m$ is a convex
combination of Chebyshev polynomials. Hence
\begin{equation}\label{eq:hall-flat}
 \max_{\mu\le\lambda\le L}|\Phi_s(\lambda)|
 =-\Phi_s(\mu)=\frac{S_N}{N}\qquad(s<N).
\end{equation}
This equal-response property proves both parts of
\cref{thm:additive}; the tensor identity, feasibility and iteration
are verified in \cref{app:additive}.

The balancing step also explains why the terminal is preserved.
Write $Q_s=U_s/u_s$. For $1\le m\le n$,
\[
 R_mH_m-(R_{m-1}-d)H_{m-1}=a_mT_m,\qquad
 d q_{n-m}=R_mQ_{n-m}-(R_m-d)Q_{n-m-1}.
\]
The second identity holds also at $m=0$; its last term is absent at
$m=n$. Substitution in $\sum_m dH_m(x)q_{n-m}(y)$ telescopes to
$\sum_m a_mT_m(x)Q_{n-m}(y)=B_N(x,y)$.
Thus equalizing the responses changes the history without changing
the Bezoutian or its terminal polynomial.

\begin{algorithm}[!htb]\small
\caption{Flat Chebyshev: equal additive responses}\label{alg:hall}
\begin{algorithmic}[1]
\Require $x_0$, $N\ge2$, $[\mu,L]$ with $0<\mu<L$
\Statex \textit{Scalar preparation}
\State $n\gets N-1$; $\Delta\gets L-\mu$; $\eta\gets(L+\mu)/\Delta$
\State $u_0\gets1$, $u_1\gets2\eta$
\For{$j=2,\ldots,n$}
 \State $u_j\gets2\eta u_{j-1}-u_{j-2}$
\EndFor
\State $C\gets\eta u_n-u_{n-1}$; $d\gets(C-1)/(2N(\eta-1))$; $S\gets u_n/2$
\For{$m=0,\ldots,n$}
 \State $\tau_{n-m}\gets(S-md)/d-1$
 \State $S\gets S+u_{n-m-1}$ if $m<n$
\EndFor
\State $\alpha_0\gets2/(L+\mu)$, $\beta_0\gets0$
\For{$s=1,\ldots,N-2$}
 \State $\alpha_s\gets4u_s/(\Delta u_{s+1})$; $\beta_s\gets u_{s-1}/u_{s+1}$
\EndFor
\State $a\gets u_{n-1}/C$; $b\gets2u_n/(\Delta C)$
\Statex \textit{Oracle iteration}
\State $V\gets x_0$, $P\gets x_0$, $G\gets0$
\For{$s=0,\ldots,N-1$}
 \State $A\gets V-P$; $V\gets V+\tau_s A$ \Comment{temporary difference}
 \State $A\gets\Oracle(V)$ \Comment{one fresh gradient}
 \State $V\gets(V+\tau_s P)/(1+\tau_s)$
 \State $G\gets(A+\tau_s G)/(1+\tau_s)$ \Comment{affine-gradient recovery}
 \If{$s<N-1$}
   \State $P\gets(1+\beta_s)V-\beta_sP-\alpha_sG$; swap $(V,P)$
 \Else
   \State $P\gets(1+a)V-aP-bG$
 \EndIf
\EndFor
\State \Return $P$
\end{algorithmic}
\end{algorithm}

The buffer $A$ first holds a query difference and is then overwritten
by the oracle answer. Restoration uses the affine linearity of the
quadratic gradient; it requires no extra oracle call.

The stochastic criterion is squared Euclidean distance with the exact
terminal \eqref{eq:terminal}. The objective gap instead uses the
$H$-weighted distance. Flat combines the prescribed terminal with the
finite variance constant using $N$ noisy calls.
For comparison, the classical prefix-Chebyshev recurrence has exact
worst-case noise MSE $\sigma^2V_N^{\rm classical}$, where
\begin{equation}\label{eq:classical-variance}
 V_N^{\rm classical}
 =\frac{16\eps^2}{\Delta^2}
       \left(\frac{N^2}{4}+\sum_{s=1}^{N-1}(N-s)^2C_s^2\right).
\end{equation}
At fixed $\mu,L$ this tends to a positive limit, whereas Flat gives
$S_N^2/N\sim1/(\mu^2N)$. Averaging can also recover $1/N$ variance;
the distinction here is preservation of the exact terminal.

\section{Linear errors: relative robustness and Hessian variation}
\label{sec:linear}

For errors proportional to the actual query distance, let
\[
 \norm{w_s}\le t\delta_s\norm{y_s-x_*},\qquad
 \delta_s\ge0,\quad \sum_s\delta_s^2\le1.
\]
The local relative gain is
\begin{equation}\label{eq:relative-gain}
 J_{\rm rel}(\mathcal R)
 :=\limsup_{t\downarrow0}\frac1{tr}
 \sup\norm{x_N-x_*-p_N(H)(x_0-x_*)},\qquad r>0.
\end{equation}
The supremum has the same conventions as before.

Alternatively, query $g_s=(H+tE_s)(y_s-x_*)$. Let
$\mathcal T_H(t;E)$ map $x_0-x_*$ to $x_N(t)-x_*$, and write
$\mathcal T'_H[E]=\partial_t\mathcal T_H(0;E)$.
Its spectral kernel and gain are
\begin{equation}\label{eq:AN}
 K_s(\lambda,\nu)=\Phi_s(\lambda)\pi_s(\nu),\qquad
 A_N(\mathcal R)=\max_{\lambda,\nu\in[\mu,L]}
          \left(\sum_{s<N}K_s(\lambda,\nu)^2\right)^{1/2}.
\end{equation}
For arbitrary linear perturbations $E_s$, this is the sharp
dimension-uniform gain from the temporal Hilbert--Schmidt norm
$(\sum_s\norm{E_s}_{\HS}^2)^{1/2}$ to the Hilbert--Schmidt norm
of the first variation, as in~\cite{PartI}. Restricting to symmetric
Hessian perturbations preserves this upper bound; the Balanced
construction attains it already for scalar perturbations.
Define also the operator-norm gain
\begin{equation}\label{eq:AN-op}
 A_N^{\rm op}(\mathcal R)
 :=\sup_{H,E}\left\{\norm{\mathcal T'_H[E]}_{
 \rm op}:\sum_{s<N}\norm{E_s}_{\rm op}^2\le1\right\},
\end{equation}
where the supremum includes all dimensions and admissible $H$.
For a general history it need not equal $A_N$.

\begin{samepage}
\begin{theorem}[Linear energy optimum]\label{thm:linear}
Set
\[
 \sigma_N^2=1+\mathbf1_{N\text{ odd}}
                         \frac{N-1}{(N+1)N^2},\qquad
 G_N=\frac{D_N}{\sqrt N}\sigma_N
     =\frac{2\eps N^{3/2}}{\Delta}\sigma_N.
\]
Every $\mathcal R\in\mathfrak C_N$ satisfies
\begin{equation}\label{eq:linear-lower}
 J_{\rm rel}(\mathcal R)\ge G_N,\qquad
 \min\{A_N(\mathcal R),A_N^{\rm op}(\mathcal R)\}
 \ge G_N.
\end{equation}
The six-slot Balanced realization in \cref{alg:stopped} satisfies
\begin{equation}\label{eq:stopped-gain}
 J_{\rm rel}=A_N=A_N^{\rm op}=G_N.
\end{equation}
Thus all three minima are attained exactly for every $N\ge2$.
The odd-horizon factor $\sigma_N=1+O(N^{-2})$ is part of the exact optimum.
The same optimum and construction coefficients hold for symmetric
matrix perturbations under either matrix energy budget.
\end{theorem}
\end{samepage}

\begin{algorithm}[p]\small
\caption{Balanced Chebyshev: equal linear sensitivity}\label{alg:stopped}
\begin{algorithmic}[1]
\Require $x_0$, $N\ge2$, $[\mu,L]$ with $0<\mu<L$
\Statex \textit{Scalar preparation: polynomial values}
\State $n\gets N-1$; $\Delta\gets L-\mu$; $\eta\gets(L+\mu)/\Delta$
\State $C_0\gets1$, $C_1\gets\eta$; $e_j\gets2-\mathbf1_{j=0}$ for $0\le j\le n$
\For{$j=2,\ldots,N$}
 \State $C_j\gets2\eta C_{j-1}-C_{j-2}$
\EndFor
\State $\omega_0,\omega_1,Z_0\gets1$; $Z_1\gets\eta$
\For{$s=2,\ldots,n$}
 \State $\displaystyle \omega_s\gets\begin{cases}
 (N+2-s-(s\bmod2))/N,&N\text{ even},\\
 (N+1)(N+1-s)/(N^2+1),&N\text{ odd},\ s\text{ even},\\
 (N+2-s)/(N+1),&N\text{ odd},\ s\text{ odd}
 \end{cases}$
 \State $Z_s\gets Z_{s-2}+\omega_s(C_s-C_{s-2})$
\EndFor
\Statex \textit{Output weights}
\For{$\sigma=0,1$}
 \State $P\gets0$, $Q\gets0$
 \For{$s=\sigma+2\lfloor(n-\sigma)/2\rfloor,\ldots,\sigma$ in steps of $-2$}
   \State $P\gets P+e_{n-s}C_{n-s}$; $R\gets Q+e_sP/2$
   \State $\displaystyle b_s\gets\frac{4Z_s}{\Delta C_N}
         \left(\frac R{\omega_s}-\frac Q{\omega_{s+2}}\right)$
         \Comment{omit the second term if $s+2\ge N$}
   \State $Q\gets R$
 \EndFor
\EndFor
\Statex \textit{Four impulse coefficients per row}
\State Interpret $h_{jk}=0$ for $j\le k$; store only $1\le j-k\le4$
\State $h_{10}\gets-2/\Delta$
\State $h_{20},h_{21}\gets-4\eta \omega_2/\Delta$ if $N>2$
\State $h_{30}\gets-2/\Delta+\omega_3[-8\eta^2/\Delta+4/(\Delta \omega_2)]$ if $N>3$
\State $(h_{31},h_{32})\gets(-8\eta^2\omega_3/\Delta,-4\omega_3Z_2/(\Delta \omega_2))$ if $N>3$
\For{$j=4,\ldots,n$}
 \State $a_j\gets2\eta \omega_j/\omega_{j-1}$; $c_j\gets \omega_j/\omega_{j-2}$
 \For{$k=\max(0,j-4),\ldots,j-1$}
   \State $\displaystyle h_{jk}\gets a_jh_{j-1,k}+(1-c_j)h_{j-2,k}
             -a_jh_{j-3,k}+c_jh_{j-4,k}$
   \Statex $\displaystyle\hspace{\algorithmicindent}\hspace{\algorithmicindent}
          {}-\frac{4\omega_j}{\Delta \omega_{j-1}}
             (Z_{j-1}\mathbf1_{k=j-1}-Z_{j-3}\mathbf1_{k=j-3})$
 \EndFor
\EndFor
\Statex \textit{Oracle iteration}
\State $X\gets x_0$; $v_0,v_1,v_2,v_3\gets x_0$
\For{$k=0,\ldots,N-1$}
 \State $G\gets\Oracle(v_0)$; $X\gets X-b_kG$
 \If{$k+4<N$}
   \State $\displaystyle v_0\gets
    a_{k+4}\frac{Z_{k+3}}{Z_{k+4}}v_3
    +(1-c_{k+4})\frac{Z_{k+2}}{Z_{k+4}}v_2
    -a_{k+4}\frac{Z_{k+1}}{Z_{k+4}}v_1$
   \Statex $\displaystyle\hspace{\algorithmicindent}\hspace{\algorithmicindent}
    {}+c_{k+4}\frac{Z_k}{Z_{k+4}}v_0
    +\frac{h_{k+4,k}}{Z_{k+4}}G$
    \Comment{one assignment, using the old predictions}
 \EndIf
 \For{$r=1,2,3$ with $k+r<N$}
   \State $v_r\gets v_r+(h_{k+r,k}/Z_{k+r})G$
 \EndFor
 \State rotate $(v_0,v_1,v_2,v_3)\gets(v_1,v_2,v_3,v_0)$
\EndFor
\State \Return $X$
\end{algorithmic}
\end{algorithm}

The query basis is obtained by averaging Chebyshev degrees of the same
parity:
\begin{equation}\label{eq:stopped-basis}
 \Psi_0=1,\quad\Psi_1=T_1,\quad
 \Psi_s=\Psi_{s-2}+\omega_s(T_s-T_{s-2}),\qquad
 Z_s=\Psi_s(\eta),\quad q_s=\Psi_s/Z_s.
\end{equation}
Here $\omega_0=\omega_1=1$ and
\begin{equation}\label{eq:stopped-D}
 \omega_s=\begin{cases}
 (N+2-s-(s\bmod2))/N,&N\text{ even},\\
 (N+1)(N+1-s)/(N^2+1),&N\text{ odd},\ s\text{ even},\\
 (N+2-s)/(N+1),&N\text{ odd},\ s\text{ odd},
 \end{cases}\qquad s\ge2.
\end{equation}
Within each parity the $\omega_s$ decrease, so $\Psi_s$ has nonnegative
Chebyshev coefficients summing to one. The matching responses have
nonnegative coefficients as well, and
\begin{equation}\label{eq:linear-balance}
 f_s(1)q_s(1)=
 \begin{cases}
 N/2,&N\text{ even},\\
 (N^2+1)/(2(N+1)),&N\text{ odd},\ s\text{ even},\\
 (N+1)/2,&N\text{ odd},\ s\text{ odd}.
 \end{cases}
\end{equation}
The common endpoint controls all spectral directions. The normalized
products, rather than the responses alone, are therefore balanced.

\Cref{alg:stopped} computes all coefficients from $(N,\mu,L)$.
Its reverse parity sums prepare the output weights $b_s$ in linear
scalar work; only four impulse coefficients $h_{jk}$ per row are
needed. The derivation is in \cref{app:stopped}. During the iteration,
$v_r$ predicts the query at $k+r$ using the answers already observed
and setting future answers to zero. Four predictions suffice.

\paragraph{Comparison with shorter recurrences.}
The classical prefix-Chebyshev recurrence has the exact gain
\begin{equation}\label{eq:classical}
 A_N^{\rm classical}
 =\frac{\eps}{\Delta}
   \left(4N^2+16\sum_{j=1}^{N-1}j^2\right)^{1/2}
 \sim\frac4{\sqrt3}\frac{\eps N^{3/2}}{\Delta}.
\end{equation}
On the scale $\eps N^{3/2}/\Delta$, the classical constant is
$4/\sqrt3=2.309401\ldots$, sine--Jacobi gives
$2.137936\ldots$~\cite[Theorem~5.2]{PartI}, and Balanced gives $2$ asymptotically.
The reductions are $13.4\%$ and $6.45\%$, respectively, at six
physical slots instead of three for the two-state recurrences.
The positive two-term class
of~\cite[Theorem~1.2]{PartII} is a smaller comparison class.

\paragraph{Why the two realizations differ.}
For even $N$ and $\sigma>0$, additive MSE optimality forces $\Phi_0(\mu)=-S_N/N$;
equality in the linear lower bound forces $\Phi_0(\mu)=-D_N/N$.
But $S_N>D_N$ (\cref{app:stopped}). Thus no history with an even
horizon can attain both exact optima.
The distinction is what is balanced: additive errors balance physical
responses, while relative errors balance response--query products,
separately within the parity classes at odd horizons. At even horizons
the fixed first query makes these demands conflict already in the
first physical response.

\section{Numerical experiments}
\label{sec:experiments}

The experiments test the two balances separately. Distributed regression
with quantized gradients tests additive energy and full stochastic MSE;
consensus with a varying channel tests local energy and stochastic
Hessian variation. The examples have explicit spectra, so the lines
predict the actual instances rather than substitute worst-case upper
bounds for algorithmic errors. The finite formulas and their derivations
are collected in \cref{app:experiments}.

\paragraph{Protocol and competitors.}
We set $L=1$ and run each method independently from $x_0$ at
\[
 N\in\{64,128,256,320,384,512,640,768,960,1024\}.
\]
Each horizon uses its own coefficients and exactly $N$ fresh oracle
calls. Prefix is the classical Chebyshev semi-iteration. LF/fractal is
the Lebedev--Finogenov ordering~\cite{LF1973}, in the recursive form
of~\cite[Definition~5]{AGZ2021}, evaluated at its dyadic horizons.
For additive noise we also use unregularized accelerated averaging
(DFB~\cite{DFB2017}, step $1/L$, momentum one) and M-ASG
\cite{AFGO2019} with $p=1$ and first stage $\lfloor N/2\rfloor$.
For Hessian variation we use sine--Jacobi~\cite{PartI}.
These are fixed configurations; the comparison does not optimize over
their tuning families. Only M-ASG uses its prescribed stage resets.

Predictions are computed before simulation, on a grid spaced by 16
calls. Stochastic points average 2048 independent realizations;
95\% intervals for ratios use 500 paired bootstrap resamples, with
the same underlying random tape across methods. Deterministic energy
points use the maximizing perturbation, and have no sampling error.
All parameters and seeds are fixed in \texttt{bezout-code/}.
The vector iterations use float64; Flat and Balanced scalar coefficients
are prepared with 80 decimal digits. Balanced is evaluated through the
normalized form of \eqref{eq:W}, with compensated terminal accumulation,
which implements the same history as \cref{alg:stopped}.

\subsection{Distributed regression with quantized gradients}

Take $d=64$, $m=4$ workers, $\mu=1/\kappa$, and
\[
 v=d^{-1/2}\mathbf1,\qquad
 H=\mu I+(1-\mu)vv^T,\qquad \rho=\mu/4.
\]
Worker $i$ has the ridge objective
\begin{equation}\label{eq:experiment-ridge}
 f_i(x)=\frac{\norm{Ax-z_i}^2}{2d}+\frac\rho2\norm{x}^2,
 \quad A=\sqrt d\,(H-\rho I)^{1/2},\quad
 z_i=\sqrt d\,(H-\rho I)^{-1/2}c_i,
 \quad \frac1m\sum_i c_i=Hx_*.
\end{equation}
Thus $\nabla f_i(x)=Hx-c_i$ and the average objective has minimizer
$x_*$. We start at zero and fix $\norm{x_*}^2=1$, with 90\% of its
energy in $v^\perp$ and 10\% in $v$. Each worker sends the componentwise
subtractive-dither quantization
\[
 Q_h(g)=h\bigl(\operatorname{round}(g/h+u)-u\bigr),\qquad
 u_j\sim\operatorname{Unif}[-\tfrac12,\tfrac12],\qquad
 h=\sigma\sqrt{12m/d}.
\]
Fresh independent dithers give the averaged gradient error covariance
$V=\sigma^2I/d$, independent of the query. We use
$\sigma/\mu=0.3$ and $\kappa\in\{100,10000\}$.

For any plotted method let $p$ be its own terminal polynomial and
$V_{\mathcal R}(\lambda)=\sum_s\Phi_s(\lambda)^2$. Its exact MSE on
this instance is
\begin{equation}\label{eq:experiment-mse}
 \mathcal E_{\mathcal R}
 =0.9p(\mu)^2+0.1p(1)^2
  +\frac{\sigma^2}{d}
       \bigl((d-1)V_{\mathcal R}(\mu)+V_{\mathcal R}(1)\bigr).
\end{equation}
The deterministic additive-energy gain is
$G_{\mathcal R}=\max_{\lambda\in\{\mu,1\}}
\sqrt{V_{\mathcal R}(\lambda)}$. It is measured separately by starting
at $x_*$ and inserting the maximizing additive error sequence.
Both quantities are divided by Prefix at the same $N$.

\begin{figure}[!tb]
 \centering
 \includegraphics[width=.91\linewidth]{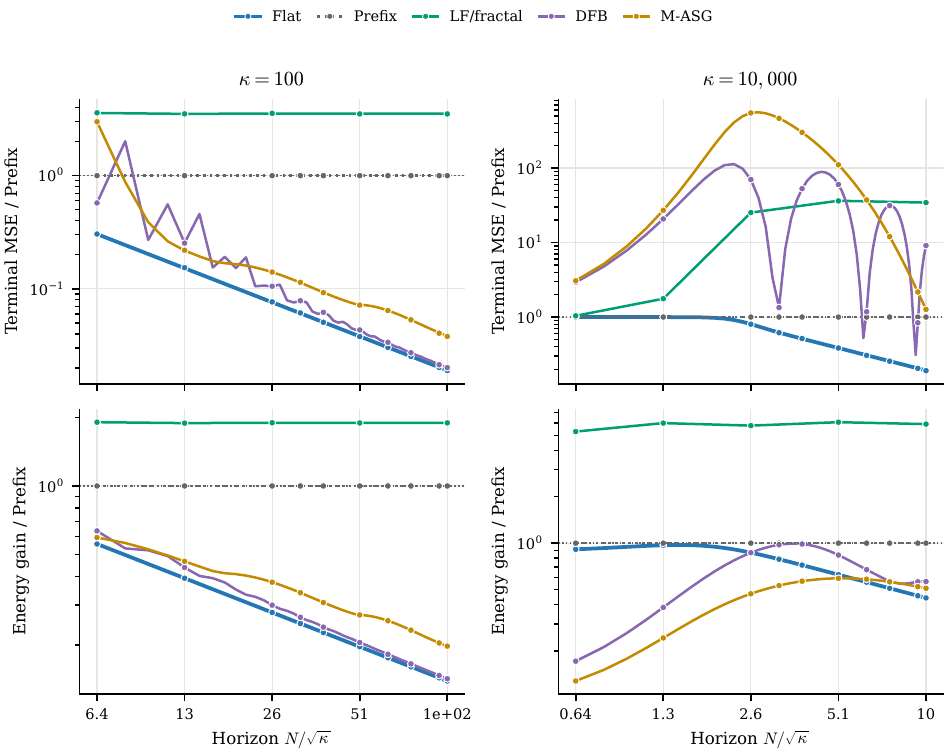}
 \caption{Distributed ridge regression with four quantized worker
 gradients. Top: full terminal MSE, including each method's own bias.
 Bottom: gain under a shared additive-energy budget. All ordinates
 are ratios to Prefix; both axes are logarithmic. Lines are exact
 finite predictions; top markers have 95\% paired-bootstrap intervals,
 and bottom markers measure the maximizing perturbation. The horizontal
 coordinate is $N/\sqrt\kappa$. LF/fractal segments join dyadic horizons.}
 \label{fig:additive}
\end{figure}

\Cref{fig:additive} resolves both the stochastic constant and the
accelerated transient. At $N=1024$, Flat's MSE is $0.0190$ and $0.1907$
times Prefix's at $\kappa=100$ and $10000$, respectively. Against DFB
the corresponding ratios are $0.943$ (95\% interval $[0.933,0.954]$)
and $0.0209$; against M-ASG they are $0.500$ and $0.150$.
At $\kappa=100$, the plotted risks of Flat and DFB become close,
and the finite improvement is modest. At $\kappa=10000$,
the averaged bias produces pronounced minima in DFB's error curve,
while Flat combines noise reduction with the prescribed accelerated
terminal. The lower panels isolate noise
sensitivity; a smaller gain alone need not give a smaller full MSE
when the terminal polynomials differ.

\subsection{Consensus with a varying inter-network channel}

Let $L_c$ be the Laplacian of a cycle with 16 vertices. Couple two
copies through corresponding vertices and minimize $f(x)=x^THx/2$
over the invariant subspace $\mathcal S$ defined below,
where
\begin{equation}\label{eq:experiment-network}
 H=\frac1{4+2a}
    \begin{pmatrix}L_c+aI&-aI\\-aI&L_c+aI\end{pmatrix},
 \qquad a=\frac2{\kappa-1},\qquad
 P=\frac12\begin{pmatrix}I&-I\\-I&I\end{pmatrix}.
\end{equation}
The initial disagreement lies in the invariant antisymmetric subspace
$\mathcal S=\{(z,-z):z\in\R^{16}\}$, where $P=I$, the minimizer is
zero, and the extreme eigenvalues of $H$ are $\mu=1/\kappa$ and $L=1$.
It has squared amplitude $0.475$ in each endpoint mode and total
squared amplitude $0.05$ spread over every other mode of $\mathcal S$.
At call $s$, the oracle is
\begin{equation}\label{eq:experiment-channel}
 g_s=(H+\delta\xi_sP)y_s,\qquad
 \Pr(\xi_s=1)=\Pr(\xi_s=-1)=\tfrac12,\qquad \delta=0.01\mu.
\end{equation}
The signs are independent. This changes one shared inter-network
conductance; all edge weights remain positive. The supplied bounds
describe the reference $H$, as in the variation model of \cref{sec:linear}.
We use $\kappa\in\{10000,40000\}$.

Write $\lambda_j$ for the active eigenvalues and $a_j$ for the fixed
initial amplitudes. The instance-specific insertion matrix is
\begin{equation}\label{eq:experiment-T}
 T_{js}=a_j\Phi_s(\lambda_j)\pi_s(\lambda_j),\qquad
 G_{\mathcal R}^{\rm loc}=\norm{T},\qquad
 \E\norm{x_N-p_N(H)x_0}^2
   =\delta^2\norm{T}_{\HS}^2+O(\delta^4).
\end{equation}
The energy point differentiates the actual iteration in a unit right
singular direction of $T$. Stochastic points instead execute the full
perturbed iteration \eqref{eq:experiment-channel}. Its expected terminal
is exactly $p_N(H)x_0$, so these points measure noise variance.
The common nominal squared error must be added to obtain full MSE.

\begin{figure}[!tb]
 \centering
 \includegraphics[width=.95\linewidth]{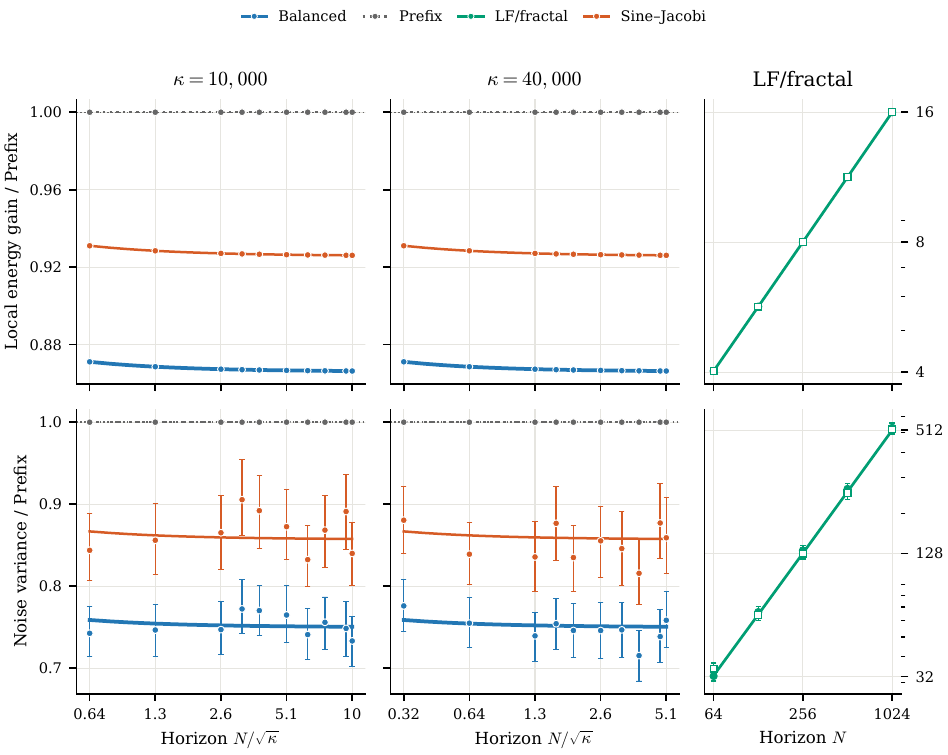}
 \caption{Consensus on two coupled cycles. Top: local temporal-energy
 gain. Bottom: finite-noise variance around the common Chebyshev
 terminal, for $\delta/\mu=0.01$. All values are divided by Prefix.
 Lines use the instance-specific first variation; markers measure
 the differentiated iteration (top) or the full noisy iteration with
 95\% intervals (bottom). Left columns: linear vertical scales and
 logarithmic $N/\sqrt\kappa$. Right column: LF/fractal on logarithmic
 scales against $N$; filled circles and open squares correspond to
 $\kappa=10000$ and $40000$. Its normalized theoretical curve is common
 to both. LF/fractal segments join dyadic horizons.}
 \label{fig:variation}
\end{figure}

\Cref{fig:variation} shows the smaller separation predicted by the
linear theory. At $N=1024$, Balanced's variance is $0.733$ and $0.759$
times Prefix's; against sine--Jacobi the ratios are $0.873$
($[0.849,0.900]$) and $0.883$ ($[0.855,0.910]$).
Thus the measured variance reduction is about 12\% against sine--Jacobi
and 25\% against Prefix. Balanced's deterministic gain ratios to
Prefix and sine--Jacobi are about $0.866$ and $0.935$, respectively.
LF/fractal has a growing loss:
at $N=1024$ its first-variation variance ratio to Prefix is $512.4$ and
its energy-gain ratio is about $16$. In this commuting model,
reordering the root steps cannot repair that loss
(\cref{prop:experiment-order}).
The conclusions concern the stated channel geometry and fixed initial
signal; independently changing arbitrary edges pose a different
comparison. Together the two figures verify the predicted balances,
including the oscillations and crossings of the averaging baselines.

\section{Conclusion}

The Bezoutian identity turns the choice of a Chebyshev-exact history
into a factorization problem. Flat attains the additive optima with
four physical vector slots; Balanced attains the linear optimum with
six, including the odd-horizon correction. Both preserve the prescribed
accelerated terminal. The even-horizon incompatibility of the optima
shows how the error model determines the appropriate realization.
Exact finite comparisons and the two application models connect these
universal bounds to physical noise sensitivity.

\textbf{Use of AI tools.} The authors used OpenAI Codex to assist with the
Lean formalization. The authors take responsibility for the resulting proofs
and code.

\appendix
\section{Realization calculus}
\label{app:bezout}

\begin{proof}[Proof of \cref{thm:bezout}]
Let $A=(a_{sj})$ be strictly lower triangular, $b=(b_s)$, and
$\mathbf1=(1,\ldots,1)^T$. On a scalar eigenspace,
\[
 \pi(\lambda)=(I+\lambda A)^{-1}\mathbf1,\quad
 \Phi(\lambda)^T=-b^T(I+\lambda A)^{-1},\quad
 p_N(\lambda)=1-\lambda b^T(I+\lambda A)^{-1}\mathbf1.
\]
Eliminating the gradients gives \eqref{eq:response}, including for
errors depending on earlier answers. Since the two matrix inverses
commute,
\[
 \frac{\lambda(I+\lambda A)^{-1}
             -\nu(I+\nu A)^{-1}}{\lambda-\nu}
   =(I+\lambda A)^{-1}(I+\nu A)^{-1}.
\]
Multiplication by $-b^T$ and $\mathbf1$ proves
\eqref{eq:physical-bezout}, hence \eqref{eq:bezout}.

The coefficient of degree $N$ in $p_N$ is nonzero. In a strictly
lower triangular $N$-stage history this forces
$b_{N-1}\prod_{s=1}^{N-1}a_{s,s-1}\ne0$. Hence the nominal
queries have exact degrees $0,\ldots,N-1$. The same unique
maximal-path argument from call $s$ to the output gives
$\deg\Phi_s=N-1-s$.
Conversely, for any such query basis with $\pi_s(0)=1$, expand
$(1-\pi_s(\lambda))/\lambda$ uniquely in
$\pi_0,\ldots,\pi_{s-1}$ to obtain $a_{sj}$; expand
$(1-p_N(\lambda))/\lambda$ in the full basis to obtain $b$.
This constructs the unique history. For each fixed $x$, expansion
of $B_N(x,\cdot)$ in the query basis is unique, so its responses
are exactly the proposed factors. Finally, setting $\nu=0$ and
then $\lambda=\nu=\mu$ proves \eqref{eq:corners}.
\end{proof}

\section{Additive balancing and its implementation}
\label{app:additive}

\begin{proof}[Proof of \cref{thm:additive}]
The generating functions
\[
 \sum_{k\ge0}U_k(y)t^k=\frac1{1-2yt+t^2},\qquad
 \frac12+\sum_{m\ge1}T_m(x)t^m
       =\frac{1-t^2}{2(1-2xt+t^2)}
\]
give, by coefficient comparison, the divided-difference expansion
\begin{equation}\label{eq:hall-expansion}
 B_N(x,y)=\tfrac12U_n(y)+\sum_{m=1}^{n}T_m(x)U_{n-m}(y)
\end{equation}
At $y=\eta$ it gives the coefficients $a_m$ in
\eqref{eq:hall-data} and
\[
 M=B_N(1,\eta)=\frac{C_N-1}{2(\eta-1)},\qquad
 \frac{4\eps M}{\Delta}=S_N.
\]
We first verify feasibility of equal masses $d=M/N$.
Since $T_N'=NU_n$ and $U_n$ is strictly increasing on $[1,\eta]$,
\[
 C_N-1=N\int_1^\eta U_n(t)\,dt<N(\eta-1)u_n,
 \quad\text{so }a_0>d.
\]
The remaining $a_m=u_{n-m}$ decrease with $m$. Thus
$A_m-(m+1)d$ is discretely concave for $m=0,\ldots,n$,
positive at zero and zero at $n$. It is nonnegative throughout.
Consequently $R_m\ge d$ and $R_m\ge a_m>0$.
This proves both $\tau_s\ge0$ and the convexity assertion for $H_m$.

Write $Q_s=U_s/u_s$. The recursions give
\[
 R_mH_m=(R_{m-1}-d)H_{m-1}+a_mT_m,\quad
 d q_{n-m}=R_mQ_{n-m}-(R_m-d)Q_{n-m-1}.
\]
The predecessor term in the first identity is omitted at $m=0$;
the final subtracted term in the second vanishes at $m=n$.
Multiplying and telescoping yields
\[
 \sum_m dH_m(x)q_{n-m}(y)
 =\sum_m a_mT_m(x)Q_{n-m}(y)=B_N(x,y).
\]
By \cref{thm:bezout}, these are the physical responses of the
constructed history. Convexity gives $|H_m|\le1$ and $H_m(1)=1$,
which proves \eqref{eq:hall-flat}.

For deterministic errors, \eqref{eq:response} and Cauchy--Schwarz
give $\norm{x_N-x_*}\le\eps r+tS_N/\sqrt N$.
For every competing history, take $H=\mu I$ and align the errors
with an initial error of norm $r$. Its supremum is at least
\[
 \eps r+t\left(\sum_s\Phi_s(\mu)^2\right)^{1/2}
 \ge\eps r+tS_N/\sqrt N,
\]
by \eqref{eq:corners}. This proves \eqref{eq:add-opt}.

Under \eqref{eq:martingale}, all cross terms in the square of
\eqref{eq:response} vanish: earlier errors are measurable before
later calls and the response matrices are deterministic. Thus
\[
 \E\norm{x_N-x_*}^2
 =\norm{p_N(H)(x_0-x_*)}^2
       +\sum_s\E\norm{\Phi_s(H)w_s}^2
 \le\eps^2r^2+\sigma^2S_N^2/N.
\]
For the lower bound use $H=\mu I$, an initial error of norm $r$,
and independent scalar errors $\pm\sigma$ with equal probabilities
in that direction. The MSE is
$\eps^2r^2+\sigma^2\sum_s\Phi_s(\mu)^2$, proving
\eqref{eq:mse-opt}. If both spectral endpoints must occur, take
$H=\diag(\mu,L)$ and use only the first eigendirection.
\end{proof}

\begin{proof}[Verification of \cref{alg:hall}]
In the absence of errors the virtual states have residuals
$U_s(z)/u_s$ and $U_{s-1}(z)/u_{s-1}$. The extrapolated query
therefore has residual $q_s$ in \eqref{eq:hall-factors}.
Restoration recovers $V$, and affine linearity of the exact gradient
gives $(\nabla f(Y)+\tau_s\nabla f(P))/(1+\tau_s)=\nabla f(V)$.
The stepsizes and momenta in \cref{alg:hall} implement the normalized
$U$ recurrence, including the startup $s=0$. At the terminal step
$T_N(z)=zU_{N-1}(z)-U_{N-2}(z)$ gives \eqref{eq:terminal}.
The graded query basis and terminal determine the history uniquely,
so the factorization gives its responses for every oracle-answer
stream, including noisy ones. The in-place version uses exactly
$(V,P,G,A)$. No additional oracle calls are made.
\end{proof}

\paragraph{Classical additive comparison.}
By symmetry of \eqref{eq:hall-expansion}, the prefix basis
$q_s=T_s/C_s$ has responses $f_0=U_n/2$ and
$f_s=C_sU_{n-s}$ for $s>0$. Each has its maximum modulus at one.
The martingale calculation above therefore gives
\eqref{eq:classical-variance}, attained at $H=\mu I$.
Writing $\eta=\cosh\theta$, one has
$\eps C_{N-k}\to e^{-k\theta}$ and
$\eps C_{N-k}\le2e^{-k\theta}$. Dominated convergence shows
$V_N^{\rm classical}\to16\Delta^{-2}\sum_{k\ge1}k^2e^{-2k\theta}>0$.
Moreover, $\norm{f_s}_{[-1,1]}\norm{q_s}_{[-1,1]}$ equals $N/2$
at $s=0$ and $N-s$ otherwise, with simultaneous attainment at
$x=y=1$. Squaring and summing these products proves
\eqref{eq:classical}; the same endpoint also attains the
operator-norm gain bound.

\section{Parity balancing and its implementation}
\label{app:stopped}

\begin{lemma}[Separation of two masses]\label{lem:two-masses}
Let $N\ge3$ be odd, $A=(N^2+1)/4$, and $B=(N^2-1)/4$.
Then
\begin{equation}\label{eq:two-masses}
 \min_{\substack{u_s,v_s\ge0\\\sum_su_s=A,\ \sum_sv_s=B}}
 \sum_{s=0}^{N-1}(u_s^2+v_s^2+4u_sv_s)
 =\frac{A^2}{(N+1)/2}+\frac{B^2}{(N-1)/2}
 =\frac{N^3}{4}\sigma_N^2.
\end{equation}
The same minimum holds for real $u_s,v_s$ if the summand is replaced by
\[
 h(u,v)=\begin{cases}u^2+v^2+4uv,&uv\ge0,\\
                         u^2+v^2+uv,&uv<0.\end{cases}
\]
\end{lemma}
\begin{proof}
First consider the signed problem. Since $h(u,v)\ge(u^2+v^2)/2$,
a minimizer exists. The function $h$ is convex in either variable
separately. Coordinatewise constrained minimization therefore gives
multipliers $\lambda,\rho$ for the two mass constraints.
At a position with $u,v\ne0$, the stationarity equations imply
\[
 2\lambda-\rho=\begin{cases}6v,&uv>0,\\3u,&uv<0.\end{cases}
\]
Thus $2\lambda-\rho$ has the strict sign of $u$ at every such position.
At a position with $u\ne0,v=0$, one has $\lambda=2u$ and
$\rho$ lies between $u$ and $4u$ by the two one-sided derivatives.
Hence $2\lambda-\rho$ has the weak sign of $u$ there.
If both positive and negative $u$ masses occurred, these conditions
would force $2\lambda-\rho=0$ and $v=0$ at every position with
$u\ne0$. But then $\lambda=2u$ precludes opposite signs of $u$.
Since $\sum_su_s=A>0$, all $u_s$ are nonnegative. Interchanging the
variables proves the same for $v_s$. The signed problem therefore
reduces to the nonnegative one.

The feasible set is compact. Choose a minimizer with the fewest
\emph{mixed} positions, meaning $u_s,v_s>0$.
No position can have $u_s=v_s=0$: splitting a pure positive mass
between its position and an empty one strictly decreases its square;
moving the entire $u$ mass of a mixed position to an empty one
strictly decreases the cross term.
There cannot be two mixed positions $i,j$. The feasible variation
\[
 (u_i,u_j,v_i,v_j)\longmapsto
 (u_i+t,u_j-t,v_i-t,v_j+t)
\]
has quadratic coefficient $-4$, contradicting local minimality.

Suppose there is one mixed position $(u,v)$, together with $m$ pure
$u$ positions and $l$ pure $v$ positions, where $m+l=N-1$.
If $m,l\ge1$, vary $u$ by $h$, distribute $-h/m$ to the pure $u$
positions, vary $v$ by $k$, and distribute $-k/l$ to the pure $v$
positions. The quadratic part is
\[
 (1+1/m)h^2+4hk+(1+1/l)k^2.
\]
Its determinant $(1+1/m)(1+1/l)-4$ is nonpositive, with equality
only when $m=l=1$. A negative determinant contradicts local
minimality. In the equality case the first variation vanishes and
the objective is constant along a null direction until a positive
mass reaches zero. The resulting minimizer either has fewer mixed
positions or has an empty position, both contradictions.
If $m=0$, all $u$ mass is at the mixed position. For a fixed value
$v$ there, the other $v$ masses minimize their squares by being equal,
so the objective is at least
\[
 A^2+v^2+4Av+\frac{(B-v)^2}{N-1}.
\]
This expression strictly increases for $v\ge0$, since
$B<2(N-1)A$. Thus $v=0$ improves the objective. The case $l=0$
is identical, using $A<2(N-1)B$.
Consequently a minimizer has disjoint nonempty supports. If the
$u$ support has size $m$, Cauchy--Schwarz gives the minimum
$A^2/m+B^2/(N-m)$, attained by equal masses on each support.
The real minimizer in $m$ is
$NA/(A+B)=N/2+1/(2N)$, so the integer minimizer is one of
$(N-1)/2,(N+1)/2$. The latter is better because $A>B$.
Substitution proves \eqref{eq:two-masses}.
\end{proof}

\begin{lemma}[Four-corner bound]\label{lem:four-corners}
For odd $N\ge3$, every real separated factorization
$B_N(x,y)=\sum_{s=0}^{N-1}f_s(x)q_s(y)$ satisfies
\begin{equation}\label{eq:four-corners}
 \frac38\sum_s\bigl[f_s(1)^2q_s(1)^2+f_s(-1)^2q_s(-1)^2\bigr]
 +\frac18\sum_s\bigl[f_s(1)^2q_s(-1)^2+f_s(-1)^2q_s(1)^2\bigr]
 \ge\frac{N^3}{4}\sigma_N^2.
\end{equation}
No degree, sign, or normalization conditions on the factors are needed.
In fact, the stronger estimate
\begin{equation}\label{eq:symmetric-four-corners}
 \frac38\sum_s\bigl[f_s(1)^2q_s(1)^2+f_s(-1)^2q_s(-1)^2\bigr]
 +\frac1{16}\sum_s\bigl[f_s(1)q_s(-1)+f_s(-1)q_s(1)\bigr]^2
 \ge\frac{N^3}{4}\sigma_N^2
\end{equation}
also holds.
\end{lemma}
\begin{proof}
For odd $N$, the four values of $B_N$ are $N^2/2$ on the diagonal
corners and $1/2$ on the off-diagonal corners. Define
\begin{gather*}
 a_s=\frac{f_s(1)+f_s(-1)}2,\quad
 b_s=\frac{f_s(1)-f_s(-1)}2,\quad
 c_s=\frac{q_s(1)+q_s(-1)}2,\quad
 d_s=\frac{q_s(1)-q_s(-1)}2,\\
 \alpha_s=a_sc_s,\qquad\beta_s=b_sd_s.
\end{gather*}
The four corner identities give $\sum_s\alpha_s=A$ and
$\sum_s\beta_s=B$, with $A,B$ as in \cref{lem:two-masses}.
The contribution of position $s$ to the left-hand side of
\eqref{eq:symmetric-four-corners} is exactly
\[
 \widetilde W_s=\alpha_s^2+\beta_s^2+\alpha_s\beta_s
                   +\frac34(a_sd_s+b_sc_s)^2
 \ge h(\alpha_s,\beta_s).
\]
When $\alpha_s\beta_s\ge0$, use
$(a_sd_s+b_sc_s)^2\ge4(a_sd_s)(b_sc_s)=4\alpha_s\beta_s$;
otherwise nonnegativity of the square suffices.
The signed form of \cref{lem:two-masses} proves
\eqref{eq:symmetric-four-corners}. Finally,
$(u+v)^2\le2(u^2+v^2)$ gives \eqref{eq:four-corners}.
\end{proof}

\begin{proof}[Proof of \cref{thm:linear}]
The scalar case $H=\mu I$ and \eqref{eq:corners} imply
\[
 \left(\sum_s[\Phi_s(\mu)\pi_s(\mu)]^2\right)^{1/2}
 \ge D_N/\sqrt N.
\]
This proves the required bound for even $N$, already for scalar
symmetric perturbations. For odd $N$, use \cref{lem:four-corners}
and the scaling $\Phi_s=-4\eps f_s/\Delta$.
Writing $V_{\lambda\nu}=\sum_sK_s(\lambda,\nu)^2$, this gives
\begin{equation}\label{eq:physical-four-corners}
 \frac38(V_{\mu\mu}+V_{LL})+
 \frac18(V_{\mu L}+V_{L\mu})\ge G_N^2.
\end{equation}
In particular, $A_N\ge G_N$.

Every $V_{\lambda\nu}^{1/2}$ is also a lower bound for
$A_N^{\rm op}$ and $J_{\rm rel}$. For $\lambda\ne\nu$, take
$H=\diag(\lambda,\nu)$, initial error $r e_2$, and
\[
 E_s=e_s\begin{pmatrix}0&1\\1&0\end{pmatrix},\qquad
 \sum_s e_s^2=1.
\]
The first variation applied to $e_2$ is
$e_1\sum_sK_s(\lambda,\nu)e_s$, whose maximum is
$V_{\lambda\nu}^{1/2}$. These symmetric perturbations have
$\sum_s\norm{E_s}_{\rm op}^2=1$, and the errors
$w_s=tE_s(y_s-x_*)$ satisfy the relative-error constraint with
$\delta_s=|e_s|$. The diagonal case uses scalar perturbations.
Thus the maximum of the four corner energies bounds both gains
from below, proving \eqref{eq:linear-lower}.

For the symmetric Hilbert--Schmidt budget, the diagonal gains are
again at least $V_{\mu\mu}^{1/2}$ and $V_{LL}^{1/2}$.
Choosing $E_s=e_s(e_1e_2^T+e_2e_1^T)/\sqrt2$ and projecting the
output onto the unit Hilbert--Schmidt matrix
$(e_1e_2^T+e_2e_1^T)/\sqrt2$ gives gain at least
\[
 \left(\sum_s\left[\frac{K_s(\mu,L)+K_s(L,\mu)}2\right]^2\right)^{1/2}.
\]
The stronger inequality \eqref{eq:symmetric-four-corners}, with
the same physical scaling, is a convex combination of these three
squared lower bounds. It proves the symmetric Hilbert--Schmidt
lower bound $G_N$ as well.

To construct the factors, let $e_0=1$, $e_j=2$ for $j>0$.
Expansion \eqref{eq:hall-expansion} and
$U_k=2T_k+2T_{k-2}+\cdots$, with constant coefficient one when
$k$ is even, show that the coefficient of $T_a(x)T_b(y)$ in
$B_N$ is $e_ae_b/2$ when $a+b\le n$ and $a+b\equiv n\pmod2$,
and zero otherwise. For $\sigma\in\{0,1\}$ put
\[
 b_i=\sigma+2i,\quad a_l=n-\sigma-2l,\quad
 0\le i,l<m_\sigma,\qquad
 C^{\sigma}_{il}=\tfrac12e_{b_i}e_{a_l}\mathbf1_{i\le l},
\]
where $m_\sigma$ is the number of indices $s<N$ of parity $\sigma$.
Here $b_i$ denotes a degree, not an output weight.
Let $m_i=\sum_l C^{\sigma}_{il}$, $S_j=\sum_{i\ge j}m_i$,
$\bar m_\sigma=S_0/m_\sigma$, and
$d_j=S_j/((m_\sigma-j)\bar m_\sigma)$.
Writing $m=m_\sigma$ and
$\chi_\sigma=\mathbf1_{N+\sigma\text{ odd}}$, these sums are
\[
 m_i=e_{b_i}(m-i-\chi_\sigma/2),\qquad
 S_j=(m-j)(m-j+1-\chi_\sigma)
       -\mathbf1_{\sigma=j=0}(m-\chi_\sigma/2).
\]
For the upper triangular all-ones matrix $J$ factor
\[
 U=J^{-1}\diag(d)J,\qquad V=U^{-1}C^{\sigma},
 \qquad C^{\sigma}=UV.
\]
Explicitly, $U_{jj}=d_j$, $U_{ij}=d_i-d_{i+1}$ for $i<j$,
and zero otherwise. Its columns sum to one. With
$R_l(j)=\sum_{i\ge j}C^{\sigma}_{il}$,
\begin{equation}\label{eq:V}
 V_{jl}=\frac{R_l(j)}{d_j}
             -\frac{R_l(j+1)}{d_{j+1}},
\end{equation}
where the second term is omitted at the last row. Its row sums are
$S_j/d_j-S_{j+1}/d_{j+1}=\bar m_\sigma$.
Summing the arithmetic sequences in the $m_i$ gives
$d_j=\omega_{\sigma+2j}$ exactly as in \eqref{eq:stopped-D}.
The columns of $U$ therefore give $\Psi_{\sigma+2j}$.

Both factors are nonnegative. This is immediate for $U$ from
\eqref{eq:stopped-D}. For $j\ge1$ and $l\ge j$,
$R_l(j)=e_{a_l}(l-j+1)$; the displayed $d_j$ satisfy
$d_{j+1}/d_j\ge(m_\sigma-j-1)/(m_\sigma-j)$, hence
\eqref{eq:V} is nonnegative. The same argument applies to the odd
block at $j=0$. In the even block,
$R_l(0)=e_{a_l}(l+1/2)$ and $R_l(1)=e_{a_l}l$.
Here $d_0=1$ and the required inequality is
$d_1\ge l/(l+1/2)$. For even $N$, $d_1=1$; for odd $N$, with
$m=m_0$, it is
\[
 d_1=\frac{2m(m-1)}{2m^2-2m+1}
 \ge\frac{2(m-1)}{2m-1}\ge\frac{l}{l+1/2}.
\]
The case $m=1$ has no such off-diagonal entry.

Define $F_{\sigma+2j}(x)=\sum_l V_{jl}T_{a_l}(x)$ and
$f_s=Z_sF_s$. The factorization $C^{\sigma}=UV$ gives
$B_N=\sum_s F_s\otimes\Psi_s=\sum_s f_s\otimes q_s$.
Nonnegativity implies
$\norm{f_s}_{[-1,1]}=Z_s\bar m_\sigma$ and
$\norm{q_s}_{[-1,1]}=1/Z_s$.
The class masses are
\[
 \bar m_0=\bar m_1=N/2\quad(N\text{ even});\qquad
 \bar m_0=\frac{N^2+1}{2(N+1)},\quad
 \bar m_1=\frac{N+1}{2}\quad(N\text{ odd}).
\]
This proves \eqref{eq:linear-balance} and
$A_N=(4\eps/\Delta)(\sum_\sigma m_\sigma\bar m_\sigma^2)^{1/2}$.
Summation gives \eqref{eq:stopped-gain}.

The same value controls arbitrary relative errors. Fix $t_0>0$ and
write $y_s^0-x_*=\pi_s(H)(x_0-x_*)$ for the nominal query. Define
finite scalar majorants recursively by
\[
 \mathsf c_s=1+(L+t_0)\sum_{j<s}|a_{sj}|\mathsf c_j,
 \qquad
 \mathsf d_s=\sum_{j<s}|a_{sj}|(L\mathsf d_j+\mathsf c_j).
\]
For $0\le t\le t_0$, the triangular query equations and
$\delta_j\le1$ give, by induction,
$\norm{y_s-x_*}\le r\mathsf c_s$ and
$\norm{y_s-y_s^0}\le tr\mathsf d_s$.
These estimates are uniform over dimensions, admissible $H$, and
all errors, including errors chosen from the preceding history.
Set $P_s=\norm{\Phi_s}_{[\mu,L]}$ and
$Q_s=\norm{\pi_s}_{[\mu,L]}$. The response identity then gives
\[
 \norm{x_N-x_*-p_N(H)(x_0-x_*)}
 \le tr\left(\sum_sP_s^2Q_s^2\right)^{1/2}
       +t^2r\left(\sum_sP_s^2\mathsf d_s^2\right)^{1/2}.
\]
In particular, the remainder constant depends only on the fixed
finite history, $L$, and $t_0$, not on the dimension or errors.
For this positive factorization the norms are attained at $\mu$
simultaneously. Scalar perturbations $w_s=te_s(y_s-x_*)$ at $H=\mu I$,
with unit profile $(e_s)$ proportional to
$(\Phi_s(\mu)\pi_s(\mu))$, attain the leading coefficient.
Thus $J_{\rm rel}$ equals the value in \eqref{eq:stopped-gain}
at both even and odd horizons.
\end{proof}

\paragraph{Scalar preparation and verification of \cref{alg:stopped}.}
The factorization above gives the output weights explicitly:
\begin{equation}\label{eq:stopped-readout}
 b_{\sigma+2j}=\frac{4\eps Z_{\sigma+2j}}{\Delta}
                  \sum_l V_{jl}C_{a_l},
\end{equation}
since $b_s=-\Phi_s(0)$. To compute these weights without forming
matrices, work backwards within each parity $\sigma$. For the degrees
$b_j=\sigma+2j$, $a_j=n-b_j$ used above, set
\[
 P_j=\sum_{l\ge j}e_{a_l}C_{a_l},\qquad
 Q_j=\sum_{i\ge j}\frac{e_{b_i}}2 P_i.
\]
Then $P_j=P_{j+1}+e_{a_j}C_{a_j}$ and
$Q_j=Q_{j+1}+e_{b_j}P_j/2$, with zero terminal sums.
Multiplying \eqref{eq:V} by $C_{a_l}$ and summing gives
\[
 \sum_lV_{jl}C_{a_l}
 =\frac{Q_j}{\omega_{b_j}}-\frac{Q_{j+1}}{\omega_{b_j+2}},
\]
where the second term is absent at the last index. These are exactly
the reverse sums $(P,Q,R)$ in \cref{alg:stopped}.
All $\omega_s$ are positive, and $Z_s\ge1$, since $\Psi_s$ is a
convex combination of $T_j$ and $C_j\ge1$.

The coefficients $h_{jk}$ in the raw
queries $Z_jy_j=Z_jx_0+\sum_{k<j}h_{jk}g_k$ are zero for $j\le k$.
The startup rows printed in \cref{alg:stopped} follow from the
startup equations and the first step of \eqref{eq:W} below. For $j\ge4$,
with $a_j=2\eta\omega_j/\omega_{j-1}$ and
$c_j=\omega_j/\omega_{j-2}$, the recurrence is
\begin{align}\label{eq:impulses}
 h_{jk}={}&a_jh_{j-1,k}+(1-c_j)h_{j-2,k}
                -a_jh_{j-3,k}+c_jh_{j-4,k}\nonumber\\
 &-\frac{4\omega_j}{\Delta \omega_{j-1}}
       (Z_{j-1}\mathbf1_{k=j-1}-Z_{j-3}\mathbf1_{k=j-3}).
\end{align}
Only the band $1\le j-k\le4$ is needed by the algorithm; its
recurrence closes within that band. These coefficients and the readout
weights require $O(N)$ scalar storage, not vector history.
To verify it, let $Q_s=Z_sy_s$ and
$W_s=(Q_s-Q_{s-2})/\omega_s$ for $s\ge2$, with $W_1=0$.
The startup equations are
\[
 Q_1=\eta x_0-2g_0/\Delta,\qquad
 W_2=2(\eta^2-1)x_0-4\eta(g_0+g_1)/\Delta.
\]
The polynomial identity for $T_s-T_{s-2}$ gives, for $s\ge2$,
\begin{equation}\label{eq:W}
 W_{s+1}=2\eta W_s-W_{s-1}
       -\frac4{\Delta \omega_s}(Z_sg_s-Z_{s-2}g_{s-2}),\qquad
 Q_{s+1}=Q_{s-1}+\omega_{s+1}W_{s+1}.
\end{equation}
Indeed on an exact quadratic, writing $Z=\eta I-2H/\Delta$,
$W_s=(T_s(Z)-T_{s-2}(Z))(x_0-x_*)+(C_s-C_{s-2})x_*$
for $s\ge2$. The $U$ recurrence and the startup equations prove
\eqref{eq:W}, including its first step. These equations define
a scalar linear history with the required nominal queries for any
oracle stream. Eliminating $W$ gives \eqref{eq:impulses} with the
startup coefficients in \cref{alg:stopped}. With future answers zero, four consecutive
raw queries obey the homogeneous fourth-order recurrence.
Adding the impulse of the new answer to all four future predictions
gives exactly \cref{alg:stopped}. By induction these predictions
equal the queries of the history defined by \eqref{eq:W}; its readout
\eqref{eq:stopped-readout} is the unique one prescribed by the
Bezoutian. The iteration uses $(v_0,v_1,v_2,v_3,X,G)$ and exactly
one call per step.

\paragraph{Hessian-variation interpretation.}
If $\Pi_\lambda$ are the spectral projectors of $H$, differentiation
of the linear history gives
\[
 \mathcal T'_H[E]=\sum_{s,\lambda,\nu}
       K_s(\lambda,\nu)\Pi_\lambda E_s\Pi_\nu.
\]
Orthogonality of the spectral blocks and Cauchy--Schwarz in $s$ yield
\[
 \norm{\mathcal T'_H[E]}_{\HS}^2
 \le A_N^2\sum_s\norm{E_s}_{\HS}^2.
\]
For unrestricted matrix perturbations equality can be realized on a
maximizing spectral pair. For Balanced, the maximizing pair is
$(\mu,\mu)$, so scalar, symmetric Hessian perturbations already
attain the coefficient.

For the operator-norm budget, use the matrix form
$\mathcal T'_H[E]=\sum_s\Phi_s(H)E_s\pi_s(H)$.
The positive factorization constructed above satisfies
$P_sQ_s=|\Phi_s(\mu)\pi_s(\mu)|$, so
\[
 \norm{\mathcal T'_H[E]}_{\rm op}
 \le\sum_sP_sQ_s\norm{E_s}_{\rm op}
 \le A_N\left(\sum_s\norm{E_s}_{\rm op}^2\right)^{1/2}.
\]
Taking $H=\mu I$ and scalar $E_s$ proportional to
$\Phi_s(\mu)\pi_s(\mu)$ gives equality. Thus
$A_N^{\rm op}=A_N$ for this construction, both with unrestricted
and with symmetric perturbations. The argument is deterministic
and imposes no independence or temporal decorrelation assumption.

\paragraph{Incompatibility of the exact optima.}
For even $N$ and $\sigma>0$, equality in the additive MSE lower bound requires all
$\Phi_s(\mu)=-S_N/N$; equality in the linear lower bound requires
all $\Phi_s(\mu)\pi_s(\mu)=-D_N/N$. Since $\pi_0=1$, both
would imply $S_N=D_N$. However,
\[
 \frac{S_N}{D_N}=\frac{T_N(\eta)-1}{N^2(\eta-1)}>1.
\]
Indeed $T_N'=NU_{N-1}$ and $U_{N-1}$ strictly increases on
$(1,\infty)$ for $N\ge2$, so the secant slope exceeds
$T_N'(1)=N^2$. This argument uses no restrictions on signs or memory.

\section{Finite comparisons and experimental predictions}
\label{app:comparisons}
\label{app:experiments}

\subsection{The plotted competitor configurations}

The following formulas specify the competitors and compute their actual
finite responses. Prefix, LF/fractal and sine--Jacobi use
\begin{equation}\label{eq:competitor-momentum}
 x_{s+1}=(1+\beta_s)x_s-\beta_sx_{s-1}-\alpha_s\Oracle(x_s),
 \qquad x_{-1}=x_0.
\end{equation}
For Prefix, $\alpha_0=2/(L+\mu)$, $\beta_0=0$, and
$\alpha_s=4C_s/(\Delta C_{s+1})$, $\beta_s=C_{s-1}/C_{s+1}$ for $s\ge1$.
For LF/fractal, $\beta_s=0$ and
\[
 \alpha_s=\left(\frac{L+\mu}2-
        \frac\Delta2\cos\frac{(\varpi_N(s+1)-1/2)\pi}{N}\right)^{-1}.
\]
Here the permutation starts with $\varpi_1=(1)$ and doubles by
interlacing $\varpi_m$ with $2m+1-\varpi_m$
\cite[Definition~5]{AGZ2021}. For sine--Jacobi, set $r_1=\eta$ and
\begin{equation}\label{eq:competitor-sine}
 \begin{aligned}
 c_s&=\frac{\sin^2(\pi s/N)}
 {4\sin(\pi(s-1/2)/N)\sin(\pi(s+1/2)/N)},&
 r_{s+1}&=\eta-c_s/r_s,\\
 \alpha_s&=\frac2{\Delta r_{s+1}},&
 \beta_s&=\frac{c_s}{r_sr_{s+1}}\qquad(1\le s<N),
 \end{aligned}
\end{equation}
with the same initial step as Prefix. These are the normalized
Jacobi coefficients of~\cite{PartI}; they preserve the terminal
\eqref{eq:terminal}.

DFB uses $y_s=2x_s-x_{s-1}$, $x_{s+1}=y_s-L^{-1}\Oracle(y_s)$,
and returns $(N+1)^{-1}\sum_{j=0}^Nx_j$
\cite[Eqs.~(3)--(4)]{DFB2017}. Its extra regularization parameter
is zero; the ridge term in \eqref{eq:experiment-ridge} remains part
of the objective. At an eigenvalue $\lambda$, define
$d_{-1}=d_0=1$ and
$d_{j+1}=(1-\lambda/L)(2d_j-d_{j-1})$. Then
\begin{equation}\label{eq:competitor-dfb}
 p^{\rm DFB}(\lambda)=\frac1{N+1}\sum_{j=0}^Nd_j,\qquad
 \Phi_s^{\rm DFB}(\lambda)
    =-\frac{1-d_{N-s}}{\lambda(N+1)}.
\end{equation}
Indeed a persistent scalar error shifts the equilibrium by $-w/\lambda$;
its accumulated response after $k$ calls is $-(1-d_k)/\lambda$.
Averaging the impulse at call $s$ over its remaining states gives
\eqref{eq:competitor-dfb}. In particular, its variance coefficient is
$\sum_{j=1}^N(1-d_j)^2/(\lambda^2(N+1)^2)$.

M-ASG uses $y_s=(1+\beta_k)x_s-\beta_kx_{s-1}$ and
$x_{s+1}=y_s-\alpha_k\Oracle(y_s)$ within stage $k$. At each stage
start the previous state is reset to the current state. We use the
parameters of~\cite[Theorem~3.4, Corollary~3.8]{AFGO2019} with $p=1$:
\begin{equation}\label{eq:competitor-masg}
 \begin{gathered}
 n_1=\lfloor N/2\rfloor,\quad \alpha_1=1/L,\quad
 B=\lceil3\sqrt\kappa\log2\rceil,\\
 n_k=2^kB,\quad \alpha_k=(4^kL)^{-1}\ (k\ge2),\qquad
 \beta_k=\frac{1-\sqrt{\mu\alpha_k}}{1+\sqrt{\mu\alpha_k}}.
 \end{gathered}
\end{equation}
The last stage stops when the total reaches $N$, including an incomplete
stage. This fixes a method even below the budget condition
$N\ge2\sqrt\kappa$ of the cited corollary; the predictions here use
its recurrence rather than extend that corollary's guarantee.

For completeness, a two-by-two propagation computes every required
physical response, including incomplete M-ASG stages. For
\eqref{eq:competitor-momentum}, set
\[
 M_s(\lambda)=
 \begin{pmatrix}1+\beta_s-\alpha_s\lambda&-\beta_s\\1&0\end{pmatrix}.
\]
For extrapolated queries replace the first row by
$((1-\alpha_s\lambda)(1+\beta_s),-(1-\alpha_s\lambda)\beta_s)$.
At a reset multiply $M_s$ on the right by
$J=\left(\begin{smallmatrix}1&0\\1&0\end{smallmatrix}\right)$.
With $e_1=(1,0)^T$, the last-iterate terminal and responses are
\begin{equation}\label{eq:competitor-transfer}
 p(\lambda)=e_1^TM_{N-1}\cdots M_0\binom11,\qquad
 \Phi_s(\lambda)=-\alpha_s e_1^TM_{N-1}\cdots M_{s+1}e_1.
\end{equation}
Empty products are identities. This follows by inserting one physical
error into the first state component and propagating it through later
steps. It also proves that the formulas concern oracle errors rather
than residuals inserted into a rearranged recurrence.

\subsection{Additive predictions and deterministic measurements}

For independent centered additive errors of covariance $V$,
\eqref{eq:response}, also valid with a different terminal $p$, gives
\begin{equation}\label{eq:experiment-general-mse}
 \E\norm{x_N-x_*}^2
 =\norm{p(H)(x_0-x_*)}^2
    +\sum_s\operatorname{tr}\bigl(\Phi_s(H)V\Phi_s(H)^T\bigr).
\end{equation}
Cross terms vanish by conditional centering. Subtractive dithering has
component variance $h^2/12$ independent of the input; independence
between workers divides it by $m$. This proves the covariance used
in \cref{sec:experiments}. The multiplicities $d-1$ and 1 and the
initial energies $0.9$ and $0.1$ then give \eqref{eq:experiment-mse}.
Thus DFB and M-ASG are compared using their own exact finite biases,
not their published upper bounds. The Flat and Balanced responses
are those already derived in \cref{app:additive,app:stopped}.

In an orthonormal eigenbasis, the map from the stacked errors to the
terminal separates into rows $(\Phi_s(\lambda))_s$. Its operator norm
is $\max_{\lambda\in\spec(H)}\sqrt{\sum_s\Phi_s(\lambda)^2}$.
It is attained by a single maximizing eigenvector and temporal profile
$\Phi_s(\lambda)/\sqrt{\sum_j\Phi_j(\lambda)^2}$. The lower panels of
\cref{fig:additive} run this physical additive sequence, of total
energy $\mu^2$, from $x_*$ and divide the measured error by $\mu$.

\subsection{Channel variation and its finite-noise interpretation}

On $\mathcal S$, the eigenvalues of \eqref{eq:experiment-network} are
\[
 \lambda_j=\frac{\ell_j+2a}{4+2a},\qquad
 \ell_j=2-2\cos(2\pi j/16),\quad 0\le j<16.
\]
For a deterministic channel profile $e=(e_s)$, differentiation of
the actual oracle gives
$\dot g_s=H\dot y_s+e_sPy_s^0$. Since $P=I$ on $\mathcal S$,
\eqref{eq:response} gives
$\dot x_N=\sum_s\Phi_s(H)e_s\pi_s(H)x_0$.
Its eigenbasis coordinates are exactly $Te$ from
\eqref{eq:experiment-T}. Hence the sharp unit-energy response is
$\norm T$, attained by its top right singular vector. This proves
the deterministic prediction and the differentiated-iteration test.

For the finite random oracle, every fixed-coefficient history has a
multilinear expansion
\[
 x_N=\sum_{I\subseteq\{0,\ldots,N-1\}}
            \delta^{|I|}v_I\prod_{s\in I}\xi_s,\qquad
 v_\varnothing=p_N(H)x_0,\quad v_{\{s\}}=T_{\cdot s}.
\]
The last equality is in the orthonormal eigenbasis.
Each oracle sign enters only at its own call, so induction on the
triangular history proves multilinearity. Products of distinct
independent centered signs are orthogonal in $L^2$, whence
\begin{equation}\label{eq:experiment-finite-variance}
 \E x_N=p_N(H)x_0,\qquad
 \E\norm{x_N-p_N(H)x_0}^2
  =\sum_{I\ne\varnothing}\delta^{2|I|}\norm{v_I}^2
  =\delta^2\norm T_{\HS}^2+O(\delta^4).
\end{equation}
The remainder is nonnegative and the expansion holds at fixed $N$.
The stochastic markers evaluate the full left-hand side. The nominal
squared bias is common to all plotted methods, so it can be added to
recover full MSE but would dilute a percentage comparison of variances.

The endpoint signal energies explain why the unrestricted gain
improvement survives this particular network geometry. For Prefix,
sine--Jacobi and Balanced the two endpoint time profiles
$K_s(\mu,\mu)$ and $K_s(1,1)$ agree up to an overall sign, and their
common squared norm is $A_N^2$. Consequently
\begin{equation}\label{eq:experiment-endpoint-transfer}
 \sqrt{0.95}\,A_N\le\norm T\le A_N,\qquad
 0.95 A_N^2\le\norm T_{\HS}^2\le A_N^2.
\end{equation}
The upper bounds follow from $\sum_j a_j^2=1$ and the spectral maximum
principles of the three methods. For the first lower bound take the
temporal direction of either endpoint profile; for the second sum
their squared entries. Writing
$c_{\sin}:=\lim_{N\to\infty}(A_N^{\rm sine}/A_N^{\rm Balanced})^2
=1.142692\ldots$ for the sine--Jacobi constant from
\cite[Theorems~5.1--5.2]{PartI}, we obtain the asymptotic variance separation
$\norm{T_{\rm sine}}_{\HS}^2/\norm{T_{\rm Balanced}}_{\HS}^2
\ge0.95c_{\sin}+o(1)=1.0855\ldots+o(1)$.
The curves use the exact matrices $T$, retaining the bulk modes and
all finite-$N$ effects.

\begin{proposition}[Root ordering in the commuting channel model]
\label{prop:experiment-order}
For every permutation of the Chebyshev root steps,
\[
 K_s(\lambda,\lambda)
 =-\alpha_s\prod_{j\ne s}(1-\alpha_j\lambda)
 =-\frac{p_N(\lambda)}{\alpha_s^{-1}-\lambda}.
\]
Permuting the roots leaves $\norm T$ and $\norm T_{\HS}$ unchanged.
It also leaves the finite-noise terminal distribution unchanged for
independent identically distributed channel signs. Its exact variance
in \eqref{eq:experiment-channel} is
\begin{equation}\label{eq:experiment-lf-finite}
 \mathcal V_{\rm LF}(\delta)
 =\sum_j a_j^2\left\{
    \prod_{s<N}\bigl[(1-\alpha_s\lambda_j)^2+\delta^2\alpha_s^2\bigr]
            -p_N(\lambda_j)^2\right\}.
\end{equation}
For the network family above, along the dyadic horizons,
\begin{equation}\label{eq:experiment-lf-growth}
 \frac{\norm{T_{\rm LF}}}{\norm{T_{\rm Prefix}}}
       \sim\frac{\sqrt N}{2},\qquad
 \frac{\norm{T_{\rm LF}}_{\HS}^2}
      {\norm{T_{\rm Prefix}}_{\HS}^2}\sim\frac N2.
\end{equation}
\end{proposition}
\begin{proof}
Multiplying the nominal prefix and physical suffix cancels their
dependence on the ordering and gives the displayed kernel; at a root
use its continuous polynomial extension. Reordering therefore only
permutes the columns of $T$. For finite noise all matrices
$I-\alpha_s(H+\delta\xi_sP)$ commute. Reordering the paired
$(\alpha_s,\xi_s)$ leaves their product unchanged, and exchangeability
of the signs proves the distributional statement.
On mode $j$, the finite multiplier is
$\prod_s(1-\alpha_s\lambda_j-\delta\alpha_s\xi_s)$.
Independence gives its second moment as the product in
\eqref{eq:experiment-lf-finite}; subtracting the squared mean and
summing the mode energies proves that formula.

Put $k_s=K_s(\mu,\mu)$ and $l_s=K_s(1,1)$ for an even horizon.
Logarithmic differentiation of $T_N$ at 1, using
$T_N'(1)=N^2$, $T_N''(1)=(N^4-N^2)/3$, gives
\[
 \norm k^2=\norm l^2
 =\frac{4\eps^2}{3\Delta^2}(2N^4+N^2),\qquad
 |\langle k,l\rangle|=\frac{4\eps^2N^2}{\Delta^2}.
\]
The endpoint contribution to $\norm T^2$ is therefore
$0.475(\norm k^2+|\langle k,l\rangle|)$, and that to
$\norm T_{\HS}^2$ is $0.95\norm k^2$.
At any fixed interior eigenvalue the squared root-step profile is
$p_N'(\lambda)^2-p_N(\lambda)p_N''(\lambda)=O(\eps^2N^2)$;
thus the finitely many bulk modes are lower order. For Prefix their
contribution is $O(\eps^2N)$, while the endpoint contribution to
both squared norms is $0.95(A_N^{\rm classical})^2
\sim0.95\cdot16\eps^2N^3/(3\Delta^2)$ by \eqref{eq:classical}.
Taking the ratios proves \eqref{eq:experiment-lf-growth}.
Finally $z(\lambda_j)=1-\ell_j/2$ is independent of $\kappa$.
The common factor $\eps/\Delta$ cancels from first-variation ratios to
Prefix, explaining the single normalized LF curve in \cref{fig:variation}.
\end{proof}

At $N=1024$, \eqref{eq:experiment-lf-finite} exceeds the leading LF
variance by $4.21\%$ and $0.262\%$ at $\kappa=10000$ and $40000$.
The corresponding exact finite LF/Prefix variance ratios are $533.8$
and $513.7$, compared with the common first-variation prediction $512.4$.
Thus the finite-noise points can depend on $\kappa$ even though the
normalized local curves coincide.


\begin{thebibliography}{99}\small
\bibitem{AGZ2021} N.~Agarwal, S.~Goel, and C.~Zhang, Acceleration via fractal learning rate schedules, ICML, PMLR 139 (2021), 87--99. \href{https://proceedings.mlr.press/v139/agarwal21a.html}{Paper}.
\bibitem{AV2021} I.~Almuslimani and G.~Vilmart, Explicit stabilized integrators for stiff optimal control problems, SIAM J.\ Sci.\ Comput.\ 43(2) (2021), A721--A743. \href{https://doi.org/10.1137/19M1294216}{DOI}.
\bibitem{Arjevani2016} Y.~Arjevani, S.~Shalev-Shwartz, and O.~Shamir, On lower and upper bounds in smooth and strongly convex optimization, J.\ Mach.\ Learn.\ Res.\ 17(126) (2016), 1--51. \href{https://jmlr.org/papers/v17/15-106.html}{Paper}.
\bibitem{AFGO2019} N.~S.~Aybat, A.~Fallah, M.~G\"urb\"uzbalaban, and A.~Ozdaglar, A universally optimal multistage accelerated stochastic gradient method, Advances in Neural Information Processing Systems 32 (2019), 8523--8534. \href{https://papers.nips.cc/paper_files/paper/2019/hash/d630553e32ae21fb1a6df39c702d2c5c-Abstract.html}{Paper}.
\bibitem{DGN2014} O.~Devolder, F.~Glineur, and Y.~Nesterov, First-order methods of smooth convex optimization with inexact oracle, Math.\ Program.\ 146(1--2) (2014), 37--75. \href{https://doi.org/10.1007/s10107-013-0677-5}{DOI}.
\bibitem{Dewilde1998} P.~Dewilde and A.-J.~van der Veen, \emph{Time-Varying Systems and Computations}, Kluwer Academic Publishers, Boston, 1998. \href{https://doi.org/10.1007/978-1-4757-2817-0}{DOI}.
\bibitem{DFB2017} A.~Dieuleveut, N.~Flammarion, and F.~Bach, Harder, better, faster, stronger convergence rates for least-squares regression, J.\ Mach.\ Learn.\ Res.\ 18(101) (2017), 1--51. \href{https://jmlr.org/papers/v18/16-335.html}{Paper}.
\bibitem{DD2018} R.~Drummond and S.~Duncan, Accelerated gradient methods with memory, arXiv:1805.09077v3 (2018). \href{https://doi.org/10.48550/arXiv.1805.09077}{DOI}.
\bibitem{FB2015} N.~Flammarion and F.~Bach, From averaging to acceleration, there is only a step-size, COLT, PMLR 40 (2015), 658--695. \href{https://proceedings.mlr.press/v40/Flammarion15.html}{Paper}.
\bibitem{Gannot2022} O.~Gannot, A frequency-domain analysis of inexact gradient methods, Math.\ Program.\ 194(1--2) (2022), 975--1016. \href{https://doi.org/10.1007/s10107-021-01665-8}{DOI}.
\bibitem{GV1961} G.~H.~Golub and R.~S.~Varga, Chebyshev semi-iterative methods, successive overrelaxation iterative methods, and second order Richardson iterative methods, Part I, Numer.\ Math.\ 3 (1961), 147--156. \href{https://doi.org/10.1007/BF01386013}{DOI}.
\bibitem{GV1961II} G.~H.~Golub and R.~S.~Varga, Chebyshev semi-iterative methods, successive overrelaxation iterative methods, and second order Richardson iterative methods, Part II, Numer.\ Math.\ 3 (1961), 157--168. \href{https://doi.org/10.1007/BF01386014}{DOI}.
\bibitem{Gurbuz2025} M.~G\"urb\"uzbalaban, Robustly stable accelerated momentum methods with a near-optimal $L_2$ gain and $H_\infty$ performance, Math.\ Oper.\ Res., Articles in Advance (2025). \href{https://doi.org/10.1287/moor.2023.0321}{DOI}.
\bibitem{GR2002} M.~H.~Gutknecht and S.~R\"ollin, The Chebyshev iteration revisited, Parallel Comput.\ 28(2) (2002), 263--283. \href{https://doi.org/10.1016/S0167-8191(01)00139-9}{DOI}.
\bibitem{HF1989} U.~Helmke and P.~A.~Fuhrmann, Bezoutians, Linear Algebra Appl.\ 122--124 (1989), 1039--1097. \href{https://doi.org/10.1016/0024-3795(89)90684-8}{DOI}.
\bibitem{Jain2018} P.~Jain, S.~M.~Kakade, R.~Kidambi, P.~Netrapalli, and A.~Sidford, Accelerating stochastic gradient descent for least squares regression, COLT, PMLR 75 (2018), 545--604. \href{https://proceedings.mlr.press/v75/jain18a.html}{Paper}.
\bibitem{Ketcheson2010} D.~I.~Ketcheson, Runge--Kutta methods with minimum storage implementations, J.\ Comput.\ Phys.\ 229(5) (2010), 1763--1773. \href{https://doi.org/10.1016/j.jcp.2009.11.006}{DOI}.
\bibitem{KLP2014} D.~I.~Ketcheson, L.~L\'oczi, and M.~Parsani, Internal error propagation in explicit Runge--Kutta methods, SIAM J.\ Numer.\ Anal.\ 52(5) (2014), 2227--2249. \href{https://doi.org/10.1137/130936245}{DOI}.
\bibitem{LF1973} V.~I.~Lebedev and S.~A.~Finogenov, Solution of the parameter ordering problem in Chebyshev iterative methods, USSR Comput.\ Math.\ Math.\ Phys.\ 13(1) (1974), 21--41. \href{https://doi.org/10.1016/0041-5553(74)90003-2}{DOI}.
\bibitem{LRP2016} L.~Lessard, B.~Recht, and A.~Packard, Analysis and design of optimization algorithms via integral quadratic constraints, SIAM J.\ Optim.\ 26(1) (2016), 57--95. \href{https://doi.org/10.1137/15M1009597}{DOI}.
\bibitem{MRJ2021} H.~Mohammadi, M.~Razaviyayn, and M.~R.~Jovanovi\'c, Robustness of accelerated first-order algorithms for strongly convex optimization problems, IEEE Trans.\ Automat.\ Control 66(6) (2021), 2480--2495. \href{https://doi.org/10.1109/TAC.2020.3008297}{DOI}.
\bibitem{NF2022} Y.~Nesterov and M.~I.~Florea, Gradient methods with memory, Optim.\ Methods Softw.\ 37(3) (2022), 936--953. \href{https://doi.org/10.1080/10556788.2020.1858831}{DOI}.
\bibitem{PartI} D.~Pasechnyuk-Vilensky and M.~Tak\'{a}\v{c}, Chebyshev-exact acceleration under Hessian variation, I: Sine--Jacobi method, arXiv:2606.16671v2 (2026). \href{https://doi.org/10.48550/arXiv.2606.16671}{DOI}.
\bibitem{PartII} D.~Pasechnyuk-Vilensky and M.~Tak\'{a}\v{c}, Chebyshev-exact acceleration under Hessian variation, II: Computer-assisted variational lower bound, arXiv:2610.05164v2 (2026). \href{https://doi.org/10.48550/arXiv.2610.05164}{DOI}.
\bibitem{PJ1992} B.~T.~Polyak and A.~B.~Juditsky, Acceleration of stochastic approximation by averaging, SIAM J.\ Control Optim.\ 30(4) (1992), 838--855. \href{https://doi.org/10.1137/0330046}{DOI}.
\bibitem{Rivlin} T.~J.~Rivlin, \emph{Chebyshev Polynomials: From Approximation Theory to Algebra and Number Theory}, 2nd ed., Dover Publications, Mineola, NY, 2020 (reprint of the 1990 Wiley edition). \href{https://store.doverpublications.com/products/9780486842332}{ISBN 978-0-486-84233-2}.
\bibitem{SW2023} T.~Stillfjord and M.~Williamson, SRKCD: A stabilized Runge--Kutta method for stochastic optimization, J.\ Comput.\ Appl.\ Math.\ 417 (2023), 114575. \href{https://doi.org/10.1016/j.cam.2022.114575}{DOI}.
\bibitem{ES2004} J.~van den Eshof and G.~L.~G.~Sleijpen, Inexact Krylov subspace methods for linear systems, SIAM J.\ Matrix Anal.\ Appl.\ 26(1) (2004), 125--153. \href{https://doi.org/10.1137/S0895479802403459}{DOI}.
\bibitem{VSL2025} B.~Van Scoy and L.~Lessard, The speed--robustness trade-off for first-order methods with additive gradient noise, arXiv:2109.05059v3 (2025). \href{https://doi.org/10.48550/arXiv.2109.05059}{DOI}.
\end{thebibliography}
\end{document}